\documentclass[11pt]{amsart}

\usepackage{amsmath,amssymb,amsthm}
\usepackage{mathtools}
\usepackage{xcolor}
\usepackage[hidelinks,hypertexnames=false]{hyperref}
\usepackage[margin=1.15in]{geometry}

\newtheorem{theorem}{Theorem}[section]
\newtheorem{proposition}[theorem]{Proposition}
\newtheorem{lemma}[theorem]{Lemma}
\newtheorem{corollary}[theorem]{Corollary}
\theoremstyle{definition}

\theoremstyle{remark}
\newtheorem{remark}[theorem]{Remark}

\numberwithin{equation}{section}

\newcommand{\D}{\mathbb{D}}
\newcommand{\R}{\mathbb{R}}
\newcommand{\T}{\mathbb{T}}
\newcommand{\Dir}{\mathcal{D}}       
\newcommand{\Ha}{H^2}

\newcommand{\dA}{\,dA}
\newcommand{\dAone}{\,dA_1}
\newcommand{\vp}{\varphi}
\newcommand{\abs}[1]{\left\lvert #1\right\rvert}
\newcommand{\norm}[1]{\left\lVert #1\right\rVert}
\newcommand{\conj}[1]{\overline{#1}}
\newcommand{\Ka}{\textup{(S)}}
\newcommand{\ipt}{\ensuremath{(\mathrm{i}_{\mathrm{pt}})}}

\newcommand{\eva}{\rho_{\varphi,\psi}}  

\begin{document}

\title[Compact differences on the Hardy space]{Differences of composition operators on the Hardy space revisited: compactness via Nevanlinna counting functions}

 \author{Eva A. Gallardo-Guti\'errez}
 \address{Eva A. Gallardo-Guti\'errez: Departamento de An\'alisis Matem\'atico y Matem\'atica Aplicada,
Facultad de Matem\'aticas,
Universidad Complutense de Madrid,
Plaza de Ciencias 3, 28040 Madrid, Spain
and
Instituto de Ciencias Matem\'aticas ICMAT (CSIC-UAM-UC3M-UCM),
Madrid, Spain}
  \email{eva.gallardo@mat.ucm.es}
  
  \author{Pekka J. Nieminen}
  \address{Pekka  J. Nieminen: Department of Mathematics and Statistics, FI-20014 University of Turku, Finland}
  \email{ pekka.nieminen@utu.fi}
  
  \author{Eero Saksman}
  \address {Eero Saksman: Department of Mathematics and Statistics, University of Helsinki,
P.O. Box 68, FI-00014 University of Helsinki, Finland}
\email{eero.saksman@helsinki.fi}
\thanks{The first author is partially supported by Plan Nacional  I+D grant no. PID2025-169474NB-C21 and by
 the Spanish Ministry of Science and Innovation, through the ``Severo Ochoa Programme for Centres of Excellence in R\&D'' CEX2023-001347. The second author was partially supported by the Vilho, Yrj\"o and Kalle V\"ais\"al\"a Foundation and the Magnus Ehrnrooth Foundation. The third author was supported by the  ``Severo Ochoa Programme for Centres of Excellence in R\&D'' CEX2023-001347 at ICMAT Madrid and by the Finnish Academy Center of Excellence
FiRST}

\date{3rd December 2026}


\begin{abstract}
We characterize compactness of the difference of two composition operators $C_\vp-C_\psi$ on $H^2$ by a pair of averaged $o(1)$-conditions  on two weighted Nevanlinna counting functions in which each preimage is weighted by the squared pseudohyperbolic distance between the symbols. This links the difference problem to Shapiro's counting-function criterion \cite{Sh87} for a single composition operator. As a consequence, the derivative-difference Carleson condition in the compactness characterization of Choe, Choi, Koo and Yang \cite{CCKY20} is redundant: the two distance-weighted pullback conditions suffice. Our proofs are self-contained and recover both the above-mentioned   Carleson measure characterization  in \cite{CCKY20} and the  reproducing-kernel characterization of Choe, Choi, Koo and Park in \cite{CCKP22}.

Finally, a somewhat technical  example using  infinite sums of  localized rational functions shows that the averages in the Nevanlinna-type condition cannot in general be removed, even when the difference is Hilbert--Schmidt. 
\end{abstract}

\maketitle

\section{Introduction and main result}\label{sec:intro}

Let $\D$ be the open unit disk in $\mathbb{C}$, and let $\Ha=\Ha(\D)$ be the
Hardy space of holomorphic functions $f(z)=\sum_{n\ge0}\hat f(n)z^n$ on $\D$
whose Taylor coefficients are square-summable, with the norm
$$\norm{f}_2^2=\sum_{n\ge0}\abs{\hat f(n)}^2 .$$
For a holomorphic self-map $\varphi$ of $\D$, the composition operator
$$C_\varphi f=f\circ\varphi$$ 
is bounded on $\Ha$ by
Littlewood's subordination principle which provides the estimate $\norm{C_\varphi}^2\le\frac{1+\abs{\varphi(0)}}{1-\abs{\varphi(0)}}.$
For general background on composition operators, see \cite{Sh93,CM95,LQ26}.

\smallskip

Since each $C_\vp$ is bounded, it is natural to ask when two composition
operators differ by a compact operator. Throughout, $\vp,\psi\colon\D\to\D$ are
fixed holomorphic self-maps, and we study the difference
\[
T=C_\vp-C_\psi .
\]
A natural way to test the compactness of $T$ is on reproducing kernels. For
$a\in\D$, the normalized reproducing kernel
\begin{equation}\label{eq:kernel}
k_a(z)=\frac{\sqrt{1-\abs{a}^2}}{1-\conj{a}z}, \qquad (z\in \D)
\end{equation}
has norm one in $\Ha$, and $k_a\to0$ weakly as $\abs{a}\to1$. A compact
operator maps weakly null sequences to norm-null ones, so if $T$ is compact, then
\begin{equation}\label{eq:S}
\norm{Tk_a}_2\longrightarrow0\qquad\text{as }\abs{a}\to1. \tag{S}
\end{equation}
We call this condition (S), after Carl Sundberg --   he conjectured in 2007 \cite{Su07} that the compactness of the difference is characterized by condition \eqref{eq:S}.

\smallskip

\smallskip

The compact-difference problem originated from  the study of the topology of the space of composition operators; see Shapiro--Sundberg \cite{SS90} and the connected-component results in \cite{GGNS08}. .
 In particular, they conjectured that $C_\vp$ and $C_\psi$ lie in the same component if and only if $T=C_\vp-C_\psi$ is compact. The conjecture turned out to be false, by the examples of Moorhouse and Toews \cite{MT03} and of Bourdon \cite{Bo03}, and it fails even in its most natural special case: the compact composition operators do not form a component \cite{GGNS08}. However, the problem of characterizing compactness of the difference  is of clear independent interest and  remained as one of the central open questions in the field. It  was also highligted by Sundberg in \cite[p. 2084]{Su05}.

\smallskip

\smallskip

Only rather recently,  Choe, Choi, Koo and Yang \cite[Theorem~1.2]{CCKY20} gave the first characterization of  compactness of $T$ on $\Ha$. Their result involves three vanishing Carleson-measure conditions: two for distance-weighted pullback measures and one for a derivative-difference measure, see \eqref{eq:3cond} below. Later on, Choe, Choi, Koo and Park \cite[Theorem~1.1]{CCKP22} resolved the conjecture of Sundberg by showing   that compactness indeed is equivalent to  (S). Their theorem allows normalized test functions with exponent $t>1/2$, the case $t=1$ being the kernel used here. 

\smallskip

\smallskip

The present paper  yields an alternative characterization of the compactness of the difference  in terms of two Nevanlinna-type joint counting function conditions answering the quest  of Shapiro and Sundberg in  \cite[p. 150, Section 5.3]{SS90}, where they wrote: `For a single composition operator, the answer to the compactness question lies in the asymptotic behavior of the Nevanlinna Counting Function of the inducing map [25] (\cite{Sh87} in the present paper). It would be of interest to obtain a similar result for differences, with perhaps some sort of joint counting function figuring into the problem.'   The two counting functions below weight each preimage in the Nevanlinna sum by the square of the pseudohyperbolic distance between the symbols, and the decay of their local averages characterizes compactness according to  Theorem~\ref{thm:main} below.

\smallskip

As a noteworthy consequence, we also obtain an improvement to the main result in \cite{CCKY20}: it follows that the derivative-difference condition in the $H^2$-criterion of \cite{CCKY20}, recalled in \cite[Theorem~3.8]{CCKP22}, follows from the other two (Corollary~\ref{cor:redundant}).  
Our proof is self-contained,  and in particular the first part of it gives a new proof of the equivalence of compactness with \Ka.

\subsection*{Precise statement of the results}
Throughout this work, $dA=\pi^{-1}\,dx\,dy$ denotes normalized area measure on
$\D$, and $m$ is normalized arc length on $\T$. We write
 $dA_1(z)=(1-|z|^2)\,dA(z)$. For
$u,v\in\D$, the pseudohyperbolic distance is
\[
\rho(u,v)=\abs{\frac{u-v}{1-\conj{v}u}},
\]
and for $a\in\D$ we let $\alpha_a$ be the disc automorphism
\[
\alpha_a(w)=\frac{a-w}{1-\conj{a}w}.
\]
The map $\alpha_a$ is an involution, $\alpha_a\circ\alpha_a=\mathrm{id}$, and it
is related to the pseudohyperbolic metric by $\rho(a,w)=\abs{\alpha_a(w)}$. For
$0<r<1$, the pseudohyperbolic disc of radius $r$ centred at $a$ is
\[
D(a,r)=\{w\in\D:\rho(w,a)<r\}.
\]
One clearly has $A(D(a,r))\asymp_r (1-|a|^2)^2$ and $A_1(D(a,r))\asymp_r (1-|a|^2)^3$.
This explains the normalizations that appear in our results.

\smallskip

We measure the pointwise distance of the symbols  by
\[
\eva(z)=\rho\bigl(\vp(z),\psi(z)\bigr),\qquad z\in\D,
\]
and we write $\Omega=\{z\in\D:\eva(z)\le 1/2\}$ for the set on which $\vp(z)$ and
$\psi(z)$ lie within pseudohyperbolic distance $1/2$ of each other. For Borel sets $E\subset\D$ we follow \cite{CCKY20,CCKP22} and define the positive measures
\begin{align}
\omega_\vp(E)&=\int_{\vp^{-1}(E)}\eva^2\abs{\vp'}^2\dAone, \label{eq:omegaphi}\\
\omega_\psi(E)&=\int_{\psi^{-1}(E)}\eva^2\abs{\psi'}^2\dAone, \label{eq:omegapsi}\\
\sigma_\vp(E)&=\int_{\vp^{-1}(E)\cap\Omega}\abs{\vp'-\psi'}^2\dAone. \label{eq:sigma}
\end{align}
By \eqref{eq:finite} below, these measures are finite. One may note that each of them controls a part
of the derivative 
$$(Tf)'=(f'\circ\vp)\,\vp'-(f'\circ\psi)\,\psi'.$$ 
The measures
$\omega_\vp$ and $\omega_\psi$ handle the terms weighted by the distance $\eva$
between the symbols. The measure $\sigma_\vp$ handles the difference
$\vp'-\psi'$ on $\Omega$, where the symbols are close.
The characterization of compactness given in \cite{CCKY20} takes the form of three conditions: for each $\omega\in\{ \omega_\vp,\; \omega_\psi,\; \sigma_\vp\}$ it holds that
\begin{eqnarray}\label{eq:3cond}
\omega\bigl(D(a,1/2)\bigr)= o\big((1-|a|^2)^3\big)\quad\textrm{as}\quad |a|\to 1^+.
\end{eqnarray}

\smallskip

\smallskip

For a nonconstant $\vp$ we define the joint Nevanlinna counting function
\[
N_{\vp,\psi}(w)=\sum_{\vp(z)=w}\eva(z)^2\log\frac1{\abs z},\qquad w\in\D\setminus\{\vp(0)\},
\]
where the zeros of $\vp-w$ are counted according to their multiplicity, and we set
$N_{\vp,\psi}(\vp(0))=0$. The value at this single point affects neither area
integrals nor boundary limits. If $\vp$ is constant, we set
$N_{\vp,\psi}\equiv0$, which is consistent because $\omega_\vp=0$ in that case.
The function $N_{\psi,\vp}$ is defined in the same way with the roles of $\vp$
and $\psi$ interchanged. 

\smallskip

Our main result is the following.

\begin{theorem}\label{thm:main}
Let $\vp,\psi\colon\D\to\D$ be holomorphic. The following are equivalent.
\begin{enumerate}
\item[(a)] $T=C_\vp-C_\psi$ is compact on $\Ha$.
\item[(b)] Condition \eqref{eq:S} holds, that is, $\norm{Tk_a}_2\to0$ as $\abs a\to1$.
\item[(c)] As $\abs a\to1$,
\begin{equation}\label{eq:nevanlinna}
\frac{1}{(1-|a|^2)^{3}}\int_{D(a,1/2)}\bigl(N_{\vp,\psi}+N_{\psi,\vp}\bigr)\dA\longrightarrow0.
\end{equation}
\item[(d)] As $\abs a\to1$,
\begin{equation}\label{eq:twomeasures}
\frac{\omega_\vp\bigl(D(a,1/2)\bigr)+\omega_\psi\bigl(D(a,1/2)\bigr)}{(1-|a|^2)^3}\longrightarrow0.
\end{equation}
\end{enumerate}
In \textup{(c)} and \textup{(d)}, the disc $D(a,1/2)$ may be replaced by
$D(a,r)$ for any fixed $r\in(0,1)$.
\end{theorem}

\smallskip

\smallskip

\smallskip

\smallskip
The following corollary verifies that  the third vanishing  Carleson measure  condition for the difference of the derivatives in  \cite[Theorem~1.2]{CCKY20} is redundant.
\begin{corollary}
\label{cor:redundant}
If condition \textup{(c)} or \textup{(d)} of Theorem~\ref{thm:main} holds,
then for every fixed $r\in(0,1)$,
\begin{equation}\label{eq:sigmalimit}
\frac{\sigma_\vp\bigl(D(a,r)\bigr)}{(1-|a|^2)^3}\longrightarrow0\qquad\text{as }\abs a\to1.
\end{equation}

\end{corollary}

\smallskip

Nieminen and Saksman \cite{NS04b} (see also \cite{DR25}) proved that the
compactness of $C_\vp-C_\psi$ on $H^p$ does not depend on $p\in[1,\infty)$.
Consequently, each of the equivalent conditions in Theorem \ref{thm:main} characterizes the compactness of
$C_\vp-C_\psi$ on every $H^p$ with $1\le p<\infty$.

\smallskip

The equivalence (a)$\iff$(b) was conjectured by Carl Sundberg and confirmed in
\cite{CCKP22}. In Section~\ref{sec:kernel} we give a short, self-contained
proof of the nontrivial implication (b)$\implies$(a), which yields
Sundberg's conjecture. In particular, we derive the compact embeddings we need
directly in Lemma~\ref{lem:embed}, without using the Carleson-measure
characterization established in \cite{CCKY20}.

\smallskip

Our proof of the remaining implications in  Theorem~\ref{thm:main}, given in Section~\ref{sec:moment},
is also self-contained. The main new ingredients are a fourth-moment estimate
combined with an interpolation argument.

\smallskip

Averaging the counting function over a fixed pseudohyperbolic disc, as in
condition~(c), is natural. For a single self-map, the Nevanlinna counting
function has the subharmonic mean value property \cite[Section 4.6]{Sh87}, so Shapiro's classical counting
function criterion can be rephrased in the same averaged form. Averaged
conditions of this kind also arise in other contexts (see the work by Gallardo-Guti\'errez, Gonz\'alez and Nicolau \cite{GGN08}). On the other hand, the joint
counting function $N_{\vp,\psi}$ needs not have the subharmonic mean value
property. The pointwise condition

\begin{equation}\label{eq:pointwise}
\lim_{\abs a\to1}\frac{N_{\vp,\psi}(a)+N_{\psi,\vp}(a)}{1-\abs a}=0
\end{equation}
naturally implies (c). The converse however fails, as the following theorem shows.

\begin{theorem}\label{thm:example}
There exist holomorphic self-maps $\vp$ and $\psi$ of $\D$ such that
$T=C_\vp-C_\psi$ is Hilbert--Schmidt on $\Ha$, but
\[
\limsup_{\abs a\to1}\frac{N_{\vp,\psi}(a)}{1-\abs a}>0.
\]
In particular, condition~\textup{(c)} of Theorem~\ref{thm:main} holds while
\eqref{eq:pointwise} fails.
\end{theorem}

The proof in Section~\ref{sec:counter} uses only rational functions,
disc automorphisms, and elementary estimates. Starting from
$(1+\xi^k)/(1-\xi^k)$, we construct functions with positive real part
whose poles are localized near a sequence of boundary points.
Their sum has fibers of growing multiplicity, while the resulting
operator difference has an integral kernel in $L^2(\T\times\T)$.
In the other direction, \eqref{eq:pointwise} is necessary
for compactness when both symbols have bounded valence; see
Remark~\ref{rem:bounded valence} below.

\smallskip

In order to close this section, we note that the literature on compactness of differences of composition operators is quite extensive, especially when action on various function spaces is considered or one allows for more general linear combinations.  Here we just mention  few important works that have served as a model or treated the   standard difference acting on Hardy spaces, besides the already mentioned  fundamental papers \cite{CCKY20,CCKP22} that provided the first characterizations (we also refer to  \cite{CCKY20,CCKP22} for references to related work).
Moorhouse \cite{Mo05} obtained an if and only if condition for (weighted) Bergman spaces in terms of the pseudohyperbolic distance between the symbols (our $\eva$), and the boundary approach of the symbols. Her condition  has been an important model for later studies in the Hardy space case, including the  present work.
Saukko \cite{Sa11,Sa12} developed methods for differences including atomic decomposition, and obtained interesting sufficient conditions in the Hardy space case,  and Dai \cite{D22} considered the finite-valent situation. The  recent paper \cite{CCKP26} studies the reproducing kernel thesis (Sundberg's conjecture) on the higher-dimensional ball.

\section{Kernel decay implies compactness}\label{sec:kernel}

In this section we prove (b)$\Rightarrow$(a). All our estimates below are true for arbitrary symbols, and we will use the assumed kernel decay only at the end.

 Throughout the paper we will  write $X\lesssim_r Y$ if $X\le C_rY$ with $C_r$ depending only on $r$, and $X\asymp_r Y$ if both $X\lesssim_rY$ and $Y\lesssim_rX$; an omitted subscript means an absolute constant.   Below we will use without mention the fact that  for $\rho(z,z')\le r<1$ one has $1-|z|^2\asymp_r 1-|z'|^2$.
 
We start with some useful auxiliary results.
For $h(z)=\sum_{n\ge0}c_nz^n\in\Ha$, orthogonality of monomials and the identity $\int_\D\abs z^{2n-2}\dAone=1/(n(n+1))$ give the well-known relations
\begin{equation}\label{eq:dirichlet}
\Dir(h):=\int_\D\abs{h'}^2\dAone=\sum_{n\ge1}\frac{n}{n+1}\abs{c_n}^2,
\end{equation}
whence
\begin{equation}\label{eq:dirichlet2}
\frac{\norm h_2^2-\abs{h(0)}^2}{2}\le\Dir(h)\le\norm h_2^2-\abs{h(0)}^2.
\end{equation}
Since we always have $0\le\eva\le1$, and $\norm\vp_2,\norm\psi_2\le1$ together with  $\abs{\vp'-\psi'}^2\le2\abs{\vp'}^2+2\abs{\psi'}^2$, it follows that
\begin{equation}\label{eq:finite}
\omega_\vp(\D)\le1,\qquad\omega_\psi(\D)\le1,\qquad\sigma_\vp(\D)\le4.
\end{equation}

\begin{lemma}
\label{lem:mult}
If $F$ is analytic on $\D$ and $\norm F_\infty\le1$, then there is the derivative-weighted embedding
\begin{equation}\label{eq:mult}
\int_\D\abs h^2\abs{F'}^2\dAone\le4\norm h_2^2\qquad(h\in\Ha).
\end{equation}
\end{lemma}

\begin{proof}
Multiplication by $F$ is a contraction on $\Ha$. Thus, writing $hF'=(Fh)'-Fh'$ and using \eqref{eq:dirichlet2} yields
\[
\int_\D\abs h^2\abs{F'}^2\dAone\le2\Dir(Fh)+2\Dir(h)\le4\norm h_2^2.\qedhere
\]
\end{proof}

\begin{proposition}\label{prop:omega}
For every fixed $r\in(0,1)$ and $\abs a\ge1/2$, one has
\begin{equation}\label{eq:omegakernel}
\frac{\omega_\vp(D(a,r))+\omega_\psi(D(a,r))}{(1-|a|^2)^3}\lesssim_r\norm{Tk_a}_2^2 .
\end{equation}
\end{proposition}

\begin{proof}
Set $F=\alpha_a\circ\vp$ and $E_a=\vp^{-1}(D(a,r))$. On $E_a$ put $\xi=\alpha_a(\vp(z))$ and $\eta=\alpha_a(\psi(z))$, so that $\abs\xi<r$. Since $1-\conj a\,\alpha_a(\xi)=(1-|a|^2)/(1-\conj a\xi)$, we have
\[
k_a(\alpha_a(\xi))=\frac{1-\conj a\xi}{\sqrt{1-|a|^2}},\qquad\text{hence}\qquad Tk_a(z)=\frac{\conj a(\eta-\xi)}{\sqrt{1-|a|^2}} .
\]
By automorphism invariance of $\rho$, $\abs{\eta-\xi}=\eva(z)\abs{1-\conj\xi\eta}\ge(1-r)\eva(z)$. Moreover, clearly
\[
\abs{F'}^2=\frac{(1-|a|^2)^2\abs{\vp'}^2}{\abs{1-\conj a\vp}^4}\qquad\text{and} \qquad \abs{1-\conj a\vp}=\frac{1-|a|^2}{\abs{1-\conj a\xi}}\le\frac{1-|a|^2}{1-r}\quad\text{on }E_a.
\]
Combining these bounds with Lemma~\ref{lem:mult} we obtain
\[
\frac{\omega_\vp(D(a,r))}{(1-|a|^2)^3}\le\frac1{\abs a^2(1-r)^6}\int_{E_a}\abs{Tk_a}^2\abs{F'}^2\dAone\le\frac{4\norm{Tk_a}_2^2}{\abs a^2(1-r)^6}.
\]
In order to treat the other measure, simply interchange $\vp$ and $\psi$.
\end{proof}

Next we deal with  the measure $\sigma_\vp$ that involves the difference of the derivatives.
\begin{proposition}\label{prop:sigma}
For every fixed $r\in(0,1)$, put $R=R(r)=(r+\tfrac12)/(1+\tfrac r2)<1$. Then, for $\abs a\ge1/2$, we may estimate
\begin{equation}\label{eq:sigmakernel}
\frac{\sigma_\vp(D(a,r))}{(1-|a|^2)^3}\lesssim_r\norm{Tk_a}_2^2+\frac{\omega_\psi(D(a,R))}{(1-|a|^2)^3}.
\end{equation}
\end{proposition}

\begin{proof}
Let $E_a=\vp^{-1}(D(a,r))$. On $E_a\cap\Omega$ we will use the abbreviations $u=\vp(z)\;$, $v=\psi(z)\;$, $A=1-\conj au\;$, and $B=1-\conj av$. Using the identity 
$$
(Tk_a)'=\sqrt{1-|a|^2}\,\conj a\,(\vp'/A^2-\psi'/B^2),
$$
 we may write
\begin{equation}\label{eq:derivdecomp}
\vp'-\psi'=\frac{A^2}{\sqrt{1-|a|^2}\,\conj a}(Tk_a)'+\Bigl(\frac{A^2}{B^2}-1\Bigr)\psi'.
\end{equation}
As before $\abs A\le (1-|a|^2)/(1-r)$. Let us abbreviate $\xi=\alpha_a(u)$ and $\eta=\alpha_a(v)$. It follows that
\[
\frac AB=\frac{1-\conj a\eta}{1-\conj a\xi},\qquad\abs{\eta-\xi}\le2\rho(u,v),\qquad\text{and}\quad \abs{1-\conj a\xi}\ge1-r,
\]
so $\abs{A/B-1}\le2\eva(z)/(1-r)$ and $\abs{A/B}\le2/(1-r)$; hence $\abs{A^2/B^2-1}\lesssim_r\eva(z)$. Since $$\abs A^4/((1-|a|^2)\abs a^2)\lesssim_r(1-|a|^2)^3\quad\text{ for }\abs a\ge1/2,$$ squaring \eqref{eq:derivdecomp} gives
\begin{equation}\label{eq:useful}
\frac{\abs{\vp'-\psi'}^2}{(1-|a|^2)^3}\lesssim_r\abs{(Tk_a)'}^2+\frac{\eva^2\abs{\psi'}^2}{(1-|a|^2)^3}\qquad\text{on }E_a\cap\Omega.
\end{equation}
On $E_a\cap\Omega$ the pseudohyperbolic triangle inequality gives
\[
\rho(a,\psi(z))\le\frac{\rho(a,\vp(z))+\eva(z)}{1+\rho(a,\vp(z))\eva(z)}<\frac{r+1/2}{1+r/2}=R,
\]
whence $\psi(z)\in D(a,R)$. Integrating \eqref{eq:useful} over $E_a\cap\Omega$ against $dA_1$ and using $\Dir(Tk_a)\le\norm{Tk_a}_2^2$ proves \eqref{eq:sigmakernel}.
\end{proof}

Our next auxiliary result recalls a couple of  easy estimates for analytic functions in terms of average size of the function in a hyperbolic neighbourhood. Thus, we define
for analytic $g$ on $\D$ and $0<r<1$ 
\[
M_g(v)=\frac1{(1-|v|^2)^3}\int_{D(v,3/4)}\abs{g}^2\dAone,\qquad
Q_{\mu,r}(w)=\frac{\mu(D(w,r))}{(1-|w|^2)^3},
\]
the latter for a finite positive Borel measure $\mu$ on $\D$.

\begin{lemma}\label{lem:local}
For analytic $g$ and $u,v\in\D$,
\begin{equation}\label{eq:local}
\abs{g(v)}^2\lesssim M_g(v),\qquad\abs{g(u)-g(v)}^2\lesssim\rho(u,v)^2M_g(v)\quad\text{if }\rho(u,v)\le\tfrac12 .
\end{equation}
More generally, $\abs{g(v)}^2\lesssim_r(1-|v|^2)^{-3}\int_{D(v,r)}\abs g^2\dAone$ for each $r\in(0,1)$.
\end{lemma}

\begin{proof}
Put $b=g\circ\alpha_v$. The substitution $w=\alpha_v(\eta)$ satisfies
\[
1-|\alpha_v(\eta)|^2=\frac{(1-|v|^2)(1-\abs\eta^2)}{\abs{1-\conj v\eta}^2},\qquad\abs{\alpha_v'(\eta)}=\frac{1-|v|^2}{\abs{1-\conj v\eta}^2},
\]
so $dA_1(w)=(1-|v|^2)^3(1-\abs\eta^2)\abs{1-\conj v\eta}^{-6}dA(\eta)$, and on $\abs\eta<r$ this is comparable to $(1-|v|^2)^3dA(\eta)$ uniformly in $v$. Hence
\[
\frac1{(1-|v|^2)^3}\int_{D(v,r)}\abs g^2\dAone\asymp_r\int_{\abs\eta<r}\abs{b(\eta)}^2\dA(\eta).
\]
The area mean-value inequality bounds $\abs{b(0)}^2=\abs{g(v)}^2$ by the right side; this is the general statement. For $r=3/4$, bound $\abs b$ on $\abs\zeta\le5/8$ by the area mean-value inequality and then apply Cauchy's estimate on circles of radius $1/8$ centered in $\abs\zeta\le1/2$. Integrating $b'$ along the segment from $0$ to $\zeta$ gives $\abs{b(\zeta)-b(0)}^2\lesssim\abs\zeta^2\int_{\abs\eta<3/4}\abs b^2\dA$ for $\abs\zeta\le1/2$. Since $b(\alpha_v(u))=g(u)$ and $\abs{\alpha_v(u)}=\rho(u,v)$, the claim \eqref{eq:local} follows.
\end{proof}

Let us recall a well-known result on compact embeddings.
\begin{lemma}
\label{lem:embed}
Let $\mu$ be a finite positive Borel measure on $\D$ and fix $r\in(0,1)$. Then
\begin{equation}\label{eq:embed}
\int_\D\abs g^2\,d\mu\lesssim_r\int_\D\abs g^2Q_{\mu,r}\dAone,\qquad
\int_\D M_g\,d\mu\lesssim\int_\D\abs g^2Q_{\mu,3/4}\dAone .
\end{equation}
If $Q_{\mu,r}(w)\to0$ as $\abs w\to1$, then $\int_\D\abs{g_n}^2d\mu\to0$ for every sequence $(g_n)$ of analytic functions that satisfies $\int_\D\abs g_n^2\dAone\leq C<\infty$ for all $n\geq 1$  and tends to zero uniformly on compact subsets of $\D$. If $r=3/4$, then also $\int_\D M_{g_n}\,d\mu\to0$.
\end{lemma}

\begin{proof}
Tonelli's theorem applies to the nonnegative integrands. By symmetry of $\rho$ and $(1-|v|^2)\asymp_r(1-|w|^2)$ for $v\in D(w,r)$,
\[
\int_\D\frac1{(1-|v|^2)^3}\int_{D(v,r)}\abs{g(w)}^2\dAone(w)\,d\mu(v)
=\int_\D\abs{g(w)}^2\Bigl(\int_{D(w,r)}\frac{d\mu(v)}{(1-|v|^2)^3}\Bigr)\dAone(w)
\lesssim_r\int_\D\abs g^2Q_{\mu,r}\dAone .
\]
Together with Lemma~\ref{lem:local} this proves both inequalities in \eqref{eq:embed}. If $Q_{\mu,r}\to0$ at the boundary, then $Q_{\mu,r}$ is bounded on $\D$, since on $\{\abs w\le t\}$ it is at most $\mu(\D)/(1-t^2)^3$. Split the right-hand integrals into a compact disk and its complement: local uniform convergence makes the first part tend to zero, and the vanishing of $Q_{\mu,r}$ together with the uniform integral bound makes the second part uniformly small.
\end{proof}

We are finally ready to complete the proof.

\begin{proposition}\label{prop:compact}
If
\begin{equation}\label{eq:threemeasures}
\omega_\vp(D(a,r))+\omega_\psi(D(a,r))+\sigma_\vp(D(a,r))\; =\;o((1-|a|^2)^3)\quad \text{as}\;\; \abs a\to1,
\end{equation}
holds for $r=3/4$,
then $T$ is compact.
\end{proposition}

\begin{proof}
A bounded operator on a Hilbert space is compact if it maps weakly null sequences to norm-null sequences. Let $f_n\rightharpoonup0$ in $\Ha$ and put $g_n=f_n'$. The sequence $(f_n)$ is bounded, and $\abs{f_n(z)}\le\norm{f_n}_2/\sqrt{1-|z|^2}$ makes it a normal family; since weak convergence gives pointwise convergence to zero, $f_n\to0$ uniformly on compact sets, and by Cauchy's formula so does $g_n$. By \eqref{eq:dirichlet2}, $\sup_n\int_\D\abs{g_n}^2\dAone\le\sup_n\norm{f_n}_2^2<\infty$. By positivity, \eqref{eq:threemeasures} gives $Q_{\mu,3/4}\to0$ for each of the measures $\mu=\omega_\vp,\omega_\psi,\sigma_\vp$, so Lemma~\ref{lem:embed} applies to each of them.

On $\D\setminus\Omega$ we have $\eva>1/2$, so $1<4\eva^2$ and we  deduce
\[
\int_{\D\setminus\Omega}\abs{(Tf_n)'}^2\dAone\le8\int_\D\abs{g_n}^2\,d(\omega_\vp+\omega_\psi)\longrightarrow0 .
\]
On $\Omega$ we use instead the decomposition
\[
(Tf_n)'=g_n(\vp)\,(\vp'-\psi')+\psi'\bigl[g_n(\vp)-g_n(\psi)\bigr].
\]
The second inequality in \eqref{eq:local}, with $u=\vp(z)$ and $v=\psi(z)$, gives
\[
\int_\Omega\abs{(Tf_n)'}^2\dAone\le2\int_\D\abs{g_n}^2\,d\sigma_\vp+2C\int_\D M_{g_n}\,d\omega_\psi\longrightarrow0,
\]
where $C$ is the constant in \eqref{eq:local}. Finally $Tf_n(0)=f_n(\vp(0))-f_n(\psi(0))\to0$, so by \eqref{eq:dirichlet2}
\[
\norm{Tf_n}_2^2\le\abs{Tf_n(0)}^2+2\Dir(Tf_n)\longrightarrow0.\qedhere
\]
\end{proof}

\begin{proof}[Proof of \textup{(b)$\Rightarrow$(a)} in Theorem~\ref{thm:main}]
Assume \Ka. By Proposition~\ref{prop:omega}, the contribution of measures  $\omega_\vp,\omega_\psi$ tends to zero at every fixed radius, in particular at $R(3/4)$, where $R(3/4)$ is as in Proposition~\ref{prop:sigma}.  Proposition~\ref{prop:sigma} then gives the vanishing of the contribution of $\sigma_\vp$ at $r=3/4$. Thus \eqref{eq:threemeasures} holds at $r=3/4$, and compactness follows from Proposition~\ref{prop:compact}.
\end{proof}

\section{The remaining implications and redundancy}\label{sec:moment}

Fix $r\in(0,1)$. Since both counting functions are nonnegative, condition \textup{(c)} of Theorem~\ref{thm:main}, with $D(a,1/2)$ replaced by $D(a,r)$, holds if and only if both conditions
\begin{equation*}
\frac1{(1-|a|^2)^3}\int_{D(a,r)}N_{\vp,\psi}\dA\longrightarrow0 \tag{i}
\end{equation*}
and
\begin{equation*}
\frac1{(1-|a|^2)^3}\int_{D(a,r)}N_{\psi,\vp}\dA\longrightarrow0 \tag{ii}
\end{equation*}
hold as $\abs a\to1$. 
We next connect these conditions to the pullback measures.

\begin{proposition}\label{prop:area}
For each fixed $r\in(0,1)$, condition \textup{(i)} is equivalent to $\omega_\vp(D(a,r))/(1-|a|^2)^3\to0$. The same holds with $\vp$ and $\psi$ interchanged.
\end{proposition}

\begin{proof} For nonconstant $\vp$ and every nonnegative Borel function $g$ on the unit disc, the area formula gives
\begin{equation}\label{eq:stanton}
\int_{\mathbb D}g(w)\,d\omega_\varphi(w)
=\int_{\mathbb D}g(\varphi(z))\,\eva(z)^2|\varphi'(z)|^2\,dA_1(z) =\int_\D g(w)\Big(\sum_{\vp(z)=w}(1-|z|^2)\eva^2(z)\Big)dA(w),
\end{equation}
where the first equality holds since $\omega_\varphi$ is the pushforward of the measure $\eva^2|\varphi'|^2\,dA_1$ under $\varphi$. The second equality is the area formula with multiplicity
\cite[Theorem~2.32]{CM95}; see also Stanton's formula in
\cite[Section~4.3]{Sh87}.
In order to prove the proposition, note first that if $\vp$ is constant, both quantities vanish identically. Otherwise, \eqref{eq:stanton} with $g=\chi_E$ implies for any Borel $E\subset\D$
\begin{equation}\label{eq:preimages}
\omega_\vp(E)=\int_E\sum_{\vp(z)=w}(1-|z|^2)\,\eva^2(z)\dA(w).
\end{equation}
The elementary inequality  $\tfrac12 (1-r^2)\leq \log(1/r)\leq 2(1-r^2)$ for $r\in [1/2,1]$ yields
\begin{equation}\label{eq:logs}
\tfrac12 (1-|z|^2)\le\log\frac1{\abs z}\le2(1-|z|^2)\qquad\text{if} \qquad \abs z\ge\tfrac12.
\end{equation}
Since $\vp$ maps $\{\abs z\le1/2\}$ onto a compact subset of $\D$, every preimage of $D(a,r)$ satisfies $\abs z>1/2$ once $\abs a$ is close enough to $1$. For such parameters $a$, \eqref{eq:logs} combined with \eqref{eq:preimages}  verifies that $\omega_\vp(D(a,r))$ and $\int_{D(a,r)}N_{\vp,\psi}\dA$ are comparable within a factor $4$.
\end{proof}

For later use the next lemma estimates the $H^p$-norm of the difference operator acting on an automorphism.
\begin{lemma}
\label{lem:lower}
For fixed $\vp,\psi$ put
\[
F_a=\alpha_a\circ\vp,\qquad G_a=\alpha_a\circ\psi,\qquad h_a=F_a-G_a.
\]
For every fixed $p>1$ and $\abs a\ge1/2$,
\begin{equation}\label{eq:lower}
\norm{h_a}_p^p\lesssim_{p,\vp,\psi}(1-|a|^2),\qquad\text{and}\qquad h_a(0)=O_{\vp,\psi}(1-|a|^2).
\end{equation}
Here $\|\cdot \|_p$ refers to the $H^p$ norm.
\end{lemma}

\begin{proof}
Let $q_a(w):=\alpha_a(w)-a=-(1-|a|^2)w/(1-\conj aw)$. Then
\begin{equation}\label{eq:p}
\norm{q_a}_p^p=(1-|a|^2)^p\int_\T\abs{1-\conj a\zeta}^{-p}dm(\zeta)\lesssim_p(1-|a|^2).
\end{equation}
Namely, after a rotation $a=t\in[1/2,1)$, one may use the bounds $\abs{1-te^{i\theta}}^2\asymp(1-t)^2+\theta^2$ for $\abs\theta\le\pi$, and extend the integral over $\R$. A simple substitution then  gives the bound $C_p(1-t)^{1-p}$, and we note that $(1-|a|^2)\asymp1-t$.

The rest follows from the triangle inequality and  the above estimate together with the well-known (see e.g. \cite[p.16]{Sh93}) easy upper bound for the norm of a composition operator on $H^p$:
$$
\|q\circ\varphi\|_p^p\leq\frac{1+\abs{\varphi(0)}}{1-\abs{\varphi(0)}}\norm q_p^p
$$
In turn, the  bound for $h_a(0)=q_a(\vp(0))-q_a(\psi(0))$ is obtained directly from the explicit formula for $q_a$.
\end{proof}

 We will use the notation
\[
b_a(w)=\frac{\alpha_a'(w)}{\sqrt{(1-|a|^2)}}=-\frac{\sqrt{1-|a|^2}}{(1-\conj aw)^2}.
\]
These functions tend to zero locally uniformly as $\abs a\to1$, and since $\alpha_a$ is inner, \eqref{eq:dirichlet2} gives $\int_\D |b_a|^2dA_1=\Dir(\alpha_a)/(1-|a|^2)\le(1-\abs a^2)/(1-|a|^2)=1$. The following proposition contains the key new ideas of the proof, as it estimates the $H^2$-norm by using the  $H^4$-norm and interpolation, see \eqref{eq:fourth} and \eqref{eq:holder} below.
\begin{proposition}
\label{prop:moment}
Assume that
\[
Q_{\omega_\varphi+\omega_\psi,r}(a)\to0
\quad\text{for some }r\in(0,1).
\] 
Then $\norm{Tk_a}_2\to0$ as $\abs a\to1$.
\end{proposition}

\begin{proof} 
Let $\mu=\omega_\vp+\omega_\psi$, so that $Q_{\mu,r}\to0$ for the given $r$. Since $F_a'=\alpha_a'(\vp)\vp'$ and $G_a'=\alpha_a'(\psi)\psi'$, we may apply \eqref{eq:stanton} to deduce
\begin{equation}\label{eq:Ja}
J_a:=\int_\D\eva^2\bigl(\abs{F_a'}^2+\abs{G_a'}^2\bigr)\dAone=\int_\D\abs{\alpha_a'}^2\,d\mu=(1-|a|^2)\int_\D\abs{b_a}^2\,d\mu=o(1-|a|^2),
\end{equation}
by Lemma~\ref{lem:embed} and the properties of $b_a$, applied along an arbitrary sequence $\abs{a_n}\to1$.

We have $\abs{h_a'}^2\le2(\abs{F_a'}^2+\abs{G_a'}^2)$. Moreover, the automorphism invariance of the pseudohyperbolic metric gives $\abs{h_a}=\eva\abs{1-\conj{G_a}F_a}\le2\eva$. Applying \eqref{eq:dirichlet2} to the bounded analytic function $h_a^2$,
\begin{equation}\label{eq:fourth}
\begin{aligned}
\norm{h_a}_4^4
&=\norm{h_a^2}_2^2\\
&\le \abs{h_a(0)}^4+2\Dir(h_a^2)
\;=\; \abs{h_a(0)}^4
  +8\int_\D\abs{h_a}^2\abs{h_a'}^2\dAone\\
&\le \abs{h_a(0)}^4+64J_a\\
& =o(1-|a|^2).
\end{aligned}
\end{equation}
where the last step uses \eqref{eq:Ja} and Lemma~\ref{lem:lower}. That lemma also gives $\norm{h_a}_{4/3}^{4/3}=O(1-|a|^2)$. H\"older's inequality with exponents $4/3$ and $4$ then yields
\begin{equation}\label{eq:holder}
\begin{aligned}
\norm{h_a}_2^2&\le \Bigl(\int_\T\abs{h_a}^{4/3}dm\Bigr)^{3/4}\Bigl(\int_\T\abs{h_a}^4dm\Bigr)^{1/4}\\
&=O((1-|a|^2))^{3/4}\,o(1-|a|^2)^{1/4}\\
&=o(1-|a|^2).
\end{aligned}
\end{equation}
The identity $k_a(\xi)=(1-\conj a\alpha_a(\xi))/\sqrt{1-|a|^2}$ verifies that  $Tk_a=-\conj a\,h_a/\sqrt{1-|a|^2}$,  and hence we finally deduce 
\[
\norm{Tk_a}_2^2=\abs a^2\norm{h_a}_2^2/(1-|a|^2)\to0
\]
as $|a|\to 1^-$.
\end{proof}

\smallskip

We are finally ready to complete the proof of the main theorem.

\smallskip

\begin{proof}[Proof of Theorem~\ref{thm:main}]
We have $k_a\rightharpoonup0$ when $\abs a\to1$, since $k_a$ has uniformly bounded norm and tends to zero uniformly in compacts of $\D$. Thus (a) implies (b). The converse is established in Section~\ref{sec:kernel}. Proposition~\ref{prop:area} verifies that  (c) is equivalent to  (d) at each fixed radius $r$. In turn, Proposition~\ref{prop:omega} gives that (b) implies (d) at every radius. Finally, Proposition~\ref{prop:moment} verifies that (d)$\Rightarrow$(b) from a single radius. This proves the theorem and the stated independence of the radius.
\end{proof}

\begin{proof}[Proof of Corollary~\ref{cor:redundant}]
By Theorem~\ref{thm:main}, (c) or (d) implies \Ka. Propositions~\ref{prop:omega} and~\ref{prop:sigma} then give \eqref{eq:sigmalimit} for every $r$.
\end{proof}

\section{The averages cannot be removed}\label{sec:counter}

We first give a very brief sketch of the construction of our counter example that proves  Theorem~\ref{thm:example}. We use as the  basic building blocks   the rational functions
$(1+\xi^k)/(1-\xi^k)$, where $k\geq 1$, which map the unit disc into the right half-space. Using a disc automorphism, subtraction of the pole
at $1$, and normalization of the imaginary constant, we may localize these functions with suitably increasing index sequence $k_n$
 near an appropriate sequance of points $c_n$ in $D$ converging tangentially to point 1, see Section \ref{subsec:blocks} below. If we denote the   sum of these functions by $H$, then $H$ has the property that it has (loosely speaking) an increasing local index near $c_n $. The self-map $\varphi$ will then be chosen to be $H/(H+2)$, and finally $\psi$ is obtained by a suitable perturbation of $H$ that differs from $H$ at the $c_n$:s, while staying overall so close to $H$ that the difference  $C_\varphi- C_\psi$ remains a
 Hilbert--Schmidt operator.

\subsection{A Hilbert--Schmidt criterion}\label{subsec:hs}

We start by writing down a condition which ensures that the difference $C_\varphi- C_\psi$ is Hilbert-Schmidt for the symbols of the form we will be using in the construction.

\begin{lemma}
\label{lem:hs}
Let $H$ be holomorphic on $\D$, with $\mathrm{Re}\,H>0$ and finite purely
imaginary boundary values almost everywhere on $\T$. Let $G$ be holomorphic
on $\D$, with $$q=\norm G_\infty:=\sup_{z\in\D}\abs{G(z)}<1,$$ and define
\begin{equation}\label{eq:symbols}
\vp=\frac{H}{H+2},\qquad
\psi=\frac{H+G}{H+G+2}.
\end{equation}
Then $\varphi$ and $\psi$  are holomorphic self-maps of $\D$. If $HG\in H^2$, then
$T=C_\vp-C_\psi$ is a Hilbert--Schmidt operator and we have
\begin{equation}\label{eq:hsbound}
\norm T_{\mathrm{HS}}^2\lesssim_q\norm G_2^2+\norm{HG}_2^2.
\end{equation}
\end{lemma}

\begin{proof}
Since $\mathrm{Re}\,(H+G)>-q>-1$, both fractions in
\eqref{eq:symbols} have modulus less than $1$ on $\D$.
Their radial boundary values also lie in $\D$ almost everywhere, because
$\mathrm{Re}\,H=0$ and $\mathrm{Re}\,G\ge-q$ there.
In boundary expressions we use these radial values and write
$s_\vp=1-\abs\vp^2$ and $s_\psi=1-\abs\psi^2$.
For $a,b\in\D$, geometric series and Parseval's identity give
\begin{align*}
\int_\T\left|\frac1{1-\conj\eta a}-\frac1{1-\conj\eta b}\right|^2dm(\eta)
&\;=\; \sum_{j\ge0}\abs{a^j-b^j}^2
\;=\; \frac1{1-|a|^2}+\frac1{1-|b|^2}-2\,\mathrm{Re}\,\frac1{1-a\conj b}\\
&=\rho(a,b)^2\left(\frac1{1-|a|^2}+\frac1{1-|b|^2}-1\right).
\end{align*}
We note that in our situation the difference operator is an integral operator with the kernel on $\T^2$ defined by
\begin{equation}\label{eq:hskernel}
K(\zeta,\eta)=\frac1{1-\conj\eta\,\vp(\zeta)}
-\frac1{1-\conj\eta\,\psi(\zeta)},
\end{equation}
at least when applied to polynomials, by Cauchy's formula, and for all $f\in H^2$ by density assuming that $K\in L^2(\T^2)$.
Thus we obtain by Fubini
\begin{equation}\label{eq:hsidentity}
\norm T_{\mathrm{HS}}^2=\norm K_{L^2(\T^2)}^2
=\int_\T\eva^2\left(\frac1{s_\vp}+\frac1{s_\psi}-1\right)dm.
\end{equation}
For the boundary values $H=it$, $t\in\R$, an easy computation verifies  that
\[
s_\vp=\frac4{|H|^2+4},\qquad
s_\psi=\frac{4(1+\mathrm{Re}\,G)}{\abs{H+G+2}^2},\qquad
\eva=\frac{\abs G}{\abs{2+\conj G}}.
\]
The integrand in \eqref{eq:hsidentity} is therefore at most
$C_q(1+|H|^2)\abs G^2$, and the claim follows.
\end{proof}

The identity \eqref{eq:hsidentity} is the standard Hilbert--Schmidt
criterion for the difference of composition operators; compare
\cite[Theorem~3.3]{AN13}.

\subsection{Localized rational functions}\label{subsec:blocks}
For $\zeta\in\T$ and each integer $k\ge1$, put
\[
q_\zeta(z)=\frac{\zeta+z}{\zeta-z},\qquad
Q_k(\xi)=\frac{1+\xi^k}{1-\xi^k}.
\]
In particular, $Q_1=q_1$ and
$\mathrm{Re}\,q_\zeta(z)=(1-|z|^2)/\abs{\zeta-z}^2>0$ on $\D$.
For $c\in\D$ we use the automorphism
\begin{equation}\label{eq:betac}
\beta_c(z)=\frac{1-\conj c}{1-c}\frac{z-c}{1-\conj cz};
\qquad \beta_c(c)=0,\quad\text{and}\quad \beta_c(1)=1.
\end{equation}
Suppose that $k\ge2$ and $\abs{1-c}\le1$ together with the identity 
\begin{equation}\label{eq:blocknormalization}
\frac{1-|c|^2}{\abs{1-c}^2}=\frac1k.
\end{equation}
We introduce now  the localized and normalized rational function
\begin{equation}\label{eq:blockdef}
R_{c,k}(z)=Q_k(\beta_c(z))-Q_1(z)
-i\,\mathrm{Im}\,Q_k(\beta_c(0)).
\end{equation}
The subtraction removes the pole at $1$ and makes $R_{c,k}(0)$ real.
Both normalizations will be useful when summing these functions. Here are some of their basic properties we will use later on:

\begin{lemma}
\label{lem:blocks}
Let $\omega=e^{2\pi i/k}$ and
$\zeta_j=\beta_c^{-1}(\omega^j)$ for $0\le j<k$.
Then
\begin{equation}\label{eq:partialfractions}
R_{c,k}(z)=\sum_{j=1}^{k-1}a_jq_{\zeta_j}(z),\qquad
a_j=\frac{\abs{\zeta_j-c}^2}{k (1-|c|^2)}>0.
\end{equation}
Consequently $\mathrm{Re}\,R_{c,k}>0$ on $\D$, and $R_{c,k}$ is purely
imaginary on $\T$ away from its poles. Moreover,
we have the identities
\begin{align}
\mathrm{Re}\,(Q_1+R_{c,k})(c)&=1,\label{eq:blockvalue}\\
(Q_1+R_{c,k})(\beta_c^{-1}(\xi))-(Q_1+R_{c,k})(c)
&=\frac{2\xi^k}{1-\xi^k},\label{eq:blocklocal}
\end{align}
and the estimates
\begin{align}
\max_{1\le j<k}\abs{\zeta_j-c}&\le\frac{k (1-|c|^2)}{2},\label{eq:polelocation}\\
R_{c,k}(0)=\sum_{j=1}^{k-1}a_j&\le k (1-|c|^2)
\qquad \text{with}\quad  \abs{R_{c,k}(c)}\le k-1.\label{eq:blocksize}
\end{align}
If $z\in\D$ is at Euclidean distance at least $d>0$ from all the poles,
then
\begin{equation}\label{eq:blocktails}
\abs{R_{c,k}(z)}\le\frac{2k (1-|c|^2)}{d}\qquad\text{and}\qquad 
\mathrm{Re}\,R_{c,k}(z)\le\frac{k (1-|c|^2) (1-|z|^2)}{d^2}.
\end{equation}
\end{lemma}

\begin{proof}
Expanding in powers of $\xi$ and summing the roots of unity gives
\[
Q_k(\xi)=\frac1k\sum_{j=0}^{k-1}q_{\omega^j}(\xi).
\]
The elementary automorphism identities give, for $\zeta_j=\beta_c^{-1}(\omega^j)$,
\[
\frac{1-\abs{\beta_c(z)}^2}{\abs{\omega^j-\beta_c(z)}^2}
=\frac{\abs{\zeta_j-c}^2}{1-|c|^2}\frac{1-|z|^2}{\abs{\zeta_j-z}^2}.
\]
With the same formula for $a_0$, the function
$Q_k\circ\beta_c-\sum_{j=0}^{k-1}a_jq_{\zeta_j}$ has zero real
part and is a purely imaginary constant. Evaluation at $0$ identifies
that constant as $i\,\mathrm{Im}\,Q_k(\beta_c(0))$.
Since $\zeta_0=1$ and $a_0=1$ by \eqref{eq:blocknormalization}, this
proves \eqref{eq:partialfractions}. The identities
\eqref{eq:blockvalue} and \eqref{eq:blocklocal} follow immediately
from \eqref{eq:blockdef} and $\beta_c(c)=0$.

For the estimates put $b=\beta_c(0)$. Direct calculation gives
\[
\abs b=\abs c,\qquad 1-b=\frac{1-|c|^2}{1-c},\qquad {\rm and}\quad
\abs{1-b}=\frac{\abs{1-c}}k\le\frac1k.
\]
Since $\beta_c^{-1}(b)=0$, the automorphism $\beta_c^{-1}$ differs
from $\alpha_b$ by a rotation. Hence
\[
\abs{\zeta_j-c}=|\beta_c^{-1}(\omega^j)-\beta_c^{-1}(0)|=|\alpha_b(\omega^j)-\alpha_b(0)|= \frac{1-|c|^2}{\abs{1-\conj b\omega^j}}.
\]
Write $d_j=\abs{1-\omega^j}$. For $1\le j<k$ we have $d_j\ge 2\sin(\pi /k)\ge 4/k$,
and hence
\begin{equation}\label{eq:sat}
\abs{1-\conj b\omega^j}\ge d_j-\frac1k\ge\frac{d_j}{2}
\qquad \text{with}\quad  \abs{\zeta_j-c}\le\frac{2(1-|c|^2)}{d_j}\le\frac{k (1-|c|^2)}{2}.
\end{equation}
Pairing $j$ with $k-j$ and using
$d_j=2\sin(\pi j/k)\ge4j/k$ for $1\le j\le k/2$ yields
\[
\sum_{j=1}^{k-1}d_j^{-2\;}\le\;\frac{k^2}{8}\sum_{l\ge1}l^{-2}
\;\le\; \frac{k^2}{4}.
\]
Consequently, using \eqref{eq:polelocation} for the second estimate, we obtain \eqref{eq:blocksize} by noting that
\begin{align*}
\sum_{j=1}^{k-1}a_j
&\le\frac{4(1-|c|^2)}{k}\sum_{j=1}^{k-1}d_j^{-2}\le k (1-|c|^2),
\end{align*}
and
\begin{align*}
\abs{R_{c,k}(c)}\;\le\; \sum_{j=1}^{k-1}\frac{2a_j}{|\zeta_j-c|}
&\;\le\; \frac{2}{k (1-|c|^2)}\sum_{j=1}^{k-1}\abs{\zeta_j-c}\;\le\;  k-1.
\end{align*}
Finally, the obvious estimates \eqref{eq:partialfractions},
$\abs{q_\zeta(z)}\le2/\abs{\zeta-z}$, and
$\mathrm{Re}\,q_\zeta(z)=(1-|z|^2)/\abs{\zeta-z}^2$ imply
\eqref{eq:blocktails} in view of \eqref{eq:blocksize}.
\end{proof}

The above  bounds express the desired for localization explicitly. Put $\zeta_c=c/\abs c$.
First of all, every pole of $R_{c,k}$ lies within $k (1-|c|^2)$ of $\zeta_c$, because we may simply estimate by \eqref{eq:sat}
\begin{equation}\label{eq:sat2}
|\zeta_j-\zeta_c|
\le |\zeta_j-c|+|c-\zeta_c|
\le \frac{k  (1-|c|^2)}{2}+(1-|c|)
\le k  (1-|c|^2).
\end{equation}
Thus, for $L\ge2$,
\begin{equation}\label{eq:boxlocalization}
\abs{z-\zeta_c}\ge Lk (1-|c|^2)
\quad\Longrightarrow\quad
\abs{R_{c,k}(z)}\le\frac2{L-1}.
\end{equation}
The set $\{z\in\D:\abs{z-\zeta_c}<k (1-|c|^2=\}$ is a boundary window that can be 
thought as a Carleson box. The stronger real-part estimate in
\eqref{eq:blocktails} will control the interaction between different windows.

\subsection{The construction}\label{subsec:construction}
For $n\ge0$ let
\begin{equation}\label{eq:parameters}
k_n=4^{n+1},\qquad D_n=16^{-k_n},\qquad c_n=r_ne^{iD_n},
\qquad\text{and}\quad  \frac{1-r_n^2}{\abs{1-r_ne^{iD_n}}^2}=\frac1{k_n}.
\end{equation}
The last equation has a unique solution $r_n\in(0,1)$: it is the
positive root of
$(k_n+1)r^2-2r\cos D_n-(k_n-1)=0$.
Write $s_n=1-\abs{c_n}^2$ and $R_n=R_{c_n,k_n}$.

\begin{lemma}[Geometry and separation]\label{lem:geometry}
For every $n\ge0$,
\begin{equation}\label{eq:parameterbounds}
\bigl\lvert\abs{1-c_n}-D_n\bigr\rvert\le D_n^2,
\qquad \frac{D_n^2}{2k_n}\le s_n\le\frac{2D_n^2}{k_n}, \quad\text{and}\quad 
\qquad \abs{c_n}\ge\frac12.
\end{equation}
The point $c_n$, the poles of $R_n$, and $D(c_n,1/2)$ lie in the annulus
\[
\mathcal A_n=\{z\in\mathbb C:D_n/2\le\abs{z-1}\le2D_n\}.
\]
For $m\ne n$, the distance between $\mathcal A_m$ and $\mathcal A_n$
is at least $D_{\min(m,n)}/4$. Furthermore,
\begin{equation}\label{eq:totals}
0<R_n(0)\le2D_n^2,\qquad
\sum_nR_n(0)\le1,\qquad \sum_n\frac{s_n}{D_n}\le\frac1{100}.
\end{equation}
\end{lemma}

\begin{proof}
Write $D=D_n$, $k=k_n$, $c=re^{iD}$ and $s=s_n$.
We have $D\le2^{-16}$ and $k\ge4$, whence $r<1<2\cos D.$
It follows that  $|1-c|^2= 1-2rcos D+r^2<1$ and hence $\abs{1-c}<1$ together with
\[
1-r\le s=\frac{\abs{1-c}^2}{k}\le\frac14\abs{1-c}.
\]
Combined with the  inequality $\abs{1-c}\le\abs{1-e^{iD}}+1-r$, this leads to
$\abs{1-c}\le4D/3$, whence $s=|1-c|^2/k\le D^2/2$. Since
$D-D^3\le\abs{1-e^{iD}}\le D$, it follows that
$\bigl\lvert\abs{1-c}-D\bigr\rvert\le s+D^3\le D^2$. Consequently $s=\abs{1-c}^2/k$ lies between $\frac{D^2}{2k}$ and $\frac{2D^2}k$, and $\abs c=r\ge1-s\ge\frac12$. 
This proves \eqref{eq:parameterbounds}.
In particular, Lemma~\ref{lem:blocks} applies and
$R_n(0)\le k_ns_n=\abs{1-c_n}^2\le2D_n^2$.

By \eqref{eq:polelocation} and \eqref{eq:parameterbounds} the poles are within $D_n^2$ of $c_n$.
Also, if $z=\alpha_{c_n}(\xi)$ with $\abs\xi<1/2$, then
$\abs{z-c_n}=s_n\abs\xi/\abs{1-\conj{c_n}\xi}\le s_n\le D_n^2$.
Thus all the specified sets lie in $\mathcal A_n$.
Since $D_{n+1}=D_n^4\le D_n/16$, the asserted separation follows from
$D_j/2-2D_{j+1}\ge D_j/4$.
Finally, $\sum_nD_n\le2D_0$ gives
$\sum_nR_n(0)\le2\sum_nD_n^2<1$ and
$\sum_ns_n/D_n\le2\sum_nD_n/k_n\le2D_0<1/100$.
\end{proof}

Define
\begin{equation}\label{eq:H}
H(z)=Q_1(z)+\sum_{n\ge0}R_n(z).
\end{equation}
By \eqref{eq:partialfractions}, on $\abs z\le r<1$ we have
$\abs{R_n(z)}\le R_n(0)(1+r)/(1-r)$, so the series converges locally
uniformly. Thus $H$ is holomorphic, $\mathrm{Re}\,H>0$, and
$1\le H(0)\le2$. Its boundary values are finite and purely imaginary
except at a countable set. Indeed, the only accumulation point of the poles
is $1$, and the tails of \eqref{eq:H} converge uniformly in a neighborhood of every
point of $\T\setminus\{1\}$, by the partial-fraction formula and
$\sum_nR_n(0)<\infty$. Away from the poles every summand is purely
imaginary on $\T$.

\begin{lemma}[Values and interaction]\label{lem:values}
Put $E_n=\sum_{m\ne n}R_m$ and $\varepsilon_n=\mathrm{Re}\,E_n(c_n)$.
Then
\begin{equation}\label{eq:interaction}
0<\varepsilon_n<\frac14\,2^{-k_n},\qquad
1\le\mathrm{Re}\,H(c_n)\le2,\qquad\text{and}\quad
\frac1{D_n}\le\abs{H(c_n)}\le\frac3{D_n}.
\end{equation}
There is a holomorphic function $h_n$ on $\D$ such that for all $\xi\in \D$ we have 
\begin{equation}\label{eq:localmodel}
H(\beta_{c_n}^{-1}(\xi))-H(c_n)
=\frac{2\xi^{k_n}}{1-\xi^{k_n}}+h_n(\xi)
\qquad\text{with} \quad  \abs{h_n(\xi)}\le\frac{2\varepsilon_n\abs\xi}{1-\abs\xi}.
\end{equation}
\end{lemma}

\begin{proof}
For $m\ne n$ and $j=\min(m,n)$, every pole of $R_m$ is at distance
at least $D_j/4$ from $c_n$. The  formulas \eqref{eq:partialfractions}  and
\eqref{eq:totals} therefore gives
\[
\begin{aligned}
\operatorname{Re}R_m(c_n)
&=\sum_{\ell=1}^{k_m-1}
a_{m,\ell}\frac{s_n}{|\zeta_{m,\ell}-c_n|^2}
\; \le \; \frac{16s_n}{D_j^2}\sum_{\ell=1}^{k_m-1}a_{m,\ell}
\; \le \; 32s_n\left(\frac{D_m}{D_j}\right)^2,
\end{aligned}
\]
and the proof of 
$ \abs{R_m(c_n)}\le16D_m^2/D_j\le16D_m
$ is analogous via just considering the behaviour of the simple partial .fractions in \eqref{eq:partialfractions}.
Since $D_m/D_n\le16^{-(m-n)}$ when $m>n$,
\[
\varepsilon_n\le32(n+1)s_n\le64D_n^2
=64\cdot2^{-8k_n}<\tfrac14\,2^{-k_n}\qquad\text{and}\quad 
 \abs{E_n(c_n)}\le32D_0< 1.
\]
Here $n+1\le k_n$ was used. By \eqref{eq:blockvalue},
$\mathrm{Re}\,H(c_n)=1+\varepsilon_n\in[1,2]$.
The bounds on $\abs{1-c_n}$, together with
$2-\abs{1-c_n}\le\abs{1+c_n}\le2$, yield
\[
\frac3{2D_n}\le\abs{Q_1(c_n)}\le\frac5{2D_n}.
\]
Since \eqref{eq:blocksize} gives
\[
\abs{H(c_n)-Q_1(c_n)}
\le(k_n-1)+1\le k_n\le\frac1{2D_n},
\]
the remaining bounds in \eqref{eq:interaction} follow; here
$k_nD_n\le4\cdot16^{-4}$ justifies the last inequality.

By \eqref{eq:blocklocal}, the error in \eqref{eq:localmodel} is
$h_n=E_n\circ\beta_{c_n}^{-1}-E_n(c_n)$.
For completeness, if $p$ is holomorphic with positive real part, the
Schwarz lemma applied to
$(p(\xi)-p(0))/(p(\xi)+\conj{p(0)})$ gives
\[
\abs{p(\xi)-p(0)}\le
\frac{2\,\mathrm{Re}\,p(0)\abs\xi}{1-\abs\xi}.
\]
Apply this with $p=E_n\circ\beta_{c_n}^{-1}$ to obtain the error bound.
\end{proof}

We now define the perturbation
\begin{equation}\label{eq:G}
G(z):=\frac14\sum_{n\ge0}(1-\beta_{c_n}(z))\frac3{3+D_nH(z)},\qquad
\end{equation}
whence both of the self-maps $\varphi$ amd $\psi$ are now defined via  formula \eqref{eq:symbols}.
\begin{lemma}
\label{lem:perturbation}
The series in \eqref{eq:G} defines a bounded holomorphic function with
$\norm G_\infty\le3/4$. Moreover, for each $n\geq 0$ we have
\begin{align}
\qquad \left|\frac3{3+D_nH(c_n)}\right|&\ge\tfrac12 ,\label{eq:pert1}\\
\left|\frac3{3+D_nH(z)}\right|&\le1\quad{\rm for\; all }\quad z\in\D\label{eq:pert2},\\
\abs{1-\beta_{c_n}}&\le\frac{8s_n}{D_n} \quad \text{\rm for}\quad z\in\D\setminus\mathcal A_n.\label{eq:pert3}
\end{align}
\end{lemma}

\begin{proof}
The first two bounds follow from $\mathrm{Re}\,H>0$ and
$D_n\abs{H(c_n)}\le3$. Direct calculation gives
\[
1-\beta_{c_n}(z)=\frac{s_n(1-z)}{(1-c_n)(1-\conj{c_n}z)}.
\]
Put $\zeta=e^{iD_n}$. For $z\in\overline\D$, we have 
$\abs{1-\conj{c_n}z}\ge\abs{c_n}\abs{\zeta-z}
\ge\frac12\abs{\zeta-z}$, and $\abs{1-c_n}\ge D_n/2$.
If $z\notin\mathcal A_n$, then
$\abs{1-z}\le2\abs{\zeta-z}$: for $\abs{1-z}<D_n/2$ use
$\abs{1-\zeta}\ge3D_n/4$, and for $\abs{1-z}>2D_n$ use
$\abs{1-\zeta}\le D_n$. This proves \eqref{eq:pert3}
.
Everywhere on $\D$ we have $\abs{1-B_{c_n}}\le2$. Since the annuli are disjoint,
\[
\sum_n\abs{1-\beta_{c_n}}\le2+8\sum_n\frac{s_n}{D_n}\le3,
\]
and It follows that $\abs G\le3/4$. On every compact subset of $\D$, all
but finitely many annuli are absent, so the tail bound in
\eqref{eq:pert3} also proves local uniform convergence.
\end{proof}

\subsection{The Hilbert--Schmidt property and the pointwise condition}

\begin{proposition}[Hilbert--Schmidt difference]\label{prop:ctcompact}
For the symbols we just constructed {\rm (}recall \eqref{eq:symbols}, \eqref{eq:H} and \eqref{eq:G}{\rm )} the difference $C_\vp-C_\psi$ is Hilbert--Schmidt on $H^2$.
\end{proposition}

\begin{proof}
Since $\mathrm{Re}\,H>0$, we have
$\abs{3+D_nH}^2\ge D_n^2\abs H^2$, and hence
\[
\norm{\frac{3H}{3+D_nH}}_\infty\le\frac3{D_n}.
\]
The automorphism $\beta_{c_n}$ has modulus one on $\T$, so
\begin{align}
\norm{1-\beta_{c_n}}_2^2
&=2-2\,\mathrm{Re}\,\beta_{c_n}(0)
=2s_n\,\mathrm{Re}\,\frac1{1-c_n}\notag\\
&=s_n\left(1+\frac{s_n}{\abs{1-c_n}^2}\right)
=s_n(1+1/k_n).
\label{eq:ellnorm}
\end{align}
Thus, recalling \eqref{eq:parameterbounds} we may estimate
\[
\sum_{n\ge0}\norm{\frac{3H(1-\beta_{c_n})}{3+D_nH}}_2
\le3\sum_{n\ge0}\frac{\sqrt{s_n(1+1/k_n)}}{D_n}
\le6\sum_{n\ge0}k_n^{-1/2}<\infty.
\]
The series $\frac14\sum_n3H(1-\beta_{c_n})/(3+D_nH)$ therefore converges in $H^2$,
and its sum is $HG$ by local uniform convergence. At this stage Lemma~\ref{lem:hs} 
proves the assertion.
\end{proof}

\begin{proposition}[Failure of the pointwise condition]\label{prop:ptfail}
Put $a_n=\vp(c_n)$. Then $\abs{a_n}\to1$ and
\[
N_{\vp,\psi}(a_n)\gtrsim D_n^2\gtrsim1-\abs{a_n}.
\]
\end{proposition}

\begin{proof}
On $\abs\xi=1/2$, \eqref{eq:localmodel} gives
\[
\left|\frac{2\xi^{k_n}}{1-\xi^{k_n}}\right|\ge2^{-k_n},
\qquad \abs{h_n(\xi)}\le2\varepsilon_n<2^{-k_n}.
\]
Rouch\'e's theorem therefore gives exactly $k_n$ zeros of
$H-H(c_n)$ in $D(c_n,1/2)$, counted with multiplicity. Since
$h\mapsto h/(h+2)$ is injective, these are exactly the preimages of
$a_n$ under $\vp$ in that disc.

At each such preimage $z$, write $\xi=\beta_{c_n}(z)$.
Then $\abs{1-\beta_{c_n}(z)}=\abs{1-\xi}\ge1/2$, while
$H(z)=H(c_n)$ gives $\abs{3/(3+D_nH(z))}\ge1/2$, where we recalled $
|H(c_n)|\le \frac{3}{D_n}$ from \eqref{eq:interaction}.

For $m\ne n$, the annuli are disjoint and
$z\in\mathcal A_n$, so \eqref{eq:pert3} yields
\[
\abs{G(z)}\ge\frac14\left(\frac14-8\sum_{m\ne n}\frac{s_m}{D_m}\right)
\ge\frac14\left(\frac14-\frac8{100}\right)>0.
\]
Direct algebra in \eqref{eq:symbols} gives
\[
\eva(z)=\frac{\abs{G(z)}}
{\abs{2+2\,\mathrm{Re}\,H(z)+\conj{G(z)}}}\gtrsim1,
\]
because $H(z)=H(c_n)$, $\mathrm{Re}\,H(c_n)\le2$ and $\abs G\le3/4$.
Since $z\in D(c_n,1/2)$, the automorphism identity also gives
\[
1-|z|^2\ge s_n\frac{1-\abs\xi}{1+\abs\xi}
\ge\frac{s_n}{3},\qquad \log\frac1{\abs z}\ge\frac{1-|z|^2}{2}.
\]
The target $a_n$ differs from $\vp(0)$, since
$\abs{H(c_n)}\ge1/D_n>2\ge H(0)$. Summing the contributions of these
$k_n$ preimages, including their multiplicities, gives
\[
N_{\vp,\psi}(a_n)\gtrsim k_ns_n\gtrsim D_n^2.
\]
Finally,
\[
1-\abs{a_n}\asymp1-\abs{a_n}^2
=\frac{4(1+\mathrm{Re}\,H(c_n))}{\abs{H(c_n)+2}^2}
\asymp D_n^2,
\]
by \eqref{eq:interaction}. This also verifies that  $\abs{a_n}\to1$.
\end{proof}

\begin{proof}[Proof of Theorem~\ref{thm:example}]
Combine Propositions~\ref{prop:ctcompact} and~\ref{prop:ptfail}.
Hilbert--Schmidt operators are compact, so condition~\textup{(c)} of
Theorem~\ref{thm:main} follows as well.
\end{proof}

\begin{remark} A very condenced look at the needed quantitative estimates in the above construction is that
The Hilbert--Schmidt bound comes from $\sum_n\sqrt{s_n}/D_n<\infty$,
while $k_ns_n\asymp1-\abs{a_n}$ prevents pointwise decay. One may also record the crucial flexibility obtained from
Rouch\'e's theorem: it counts total multiplicity in the disc; no individual zero of
order $k_n$ at its centre is needed.
\end{remark}

\begin{remark}
\label{rem:bounded valence}
For mappings of bounded valence the average in the counting function condition is not needed. Namely, if $C_\vp-C_\psi$ is compact and $\vp$ has valence bounded by a finite
integer $M$, counting multiplicities, then 
\begin{equation}\label{eq:pointwise1}
\frac{N_{\varphi,\psi}(w)}{1-|w|}\longrightarrow0
\qquad (|w|\to1) 
\end{equation}
 holds. Especially, If both symbols have bounded valence,
compactness is equivalent to \eqref{eq:pointwise1} and its symmetric analogue.

In order to see this, assume that $\vp$ has bounded valency.
Let $\vp(z)=w$. The formula for $k_w$ gives
\[
\abs{Tk_w(z)}^2=\frac{\abs w^2}{(1-|w|^2)}\rho(w,\psi(z))^2.
\]
By the point-evaluation estimate $(1-|z|^2)\abs{h(z)}^2\le\norm h_2^2$,
summing over the fiber, with multiplicities, yields
\[
\frac{\abs w^2}{(1-|w|^2)}\sum_{\vp(z)=w}(1-|z|^2)\eva(z)^2
=\sum_{\vp(z)=w}(1-|z|^2)\abs{Tk_w(z)}^2
\le M\norm{Tk_w}_2^2\longrightarrow0.
\]
For $\abs w$ sufficiently close to $1$, all preimages satisfy
$\abs z>1/2$, so \eqref{eq:logs} proves \ipt. Interchanging the symbols
proves necessity of \eqref{eq:pointwise} when both have bounded valence.
Its sufficiency follows from Theorem~\ref{thm:main}, since pointwise decay
implies averaged decay.
\end{remark}

\bigskip\bigskip

\noindent{\bf AI declaration:}  Majority of the results are based on an old research project (started already almost 20 years ago!). LLM was used only in the very late  part of the work, and then it was very helpful in several ways: in organizing our old notes, in the technicalities  of the example in Section \ref{sec:counter}, and it provided the extremely simple and effective way to implement our idea of using interpolation towards the main theorem.


\end{document}